\documentclass[12pt]{article}

\usepackage{geometry} 
\usepackage{latexsym}
\usepackage{amssymb}
\usepackage{amsthm}
\usepackage{amsmath,amsfonts}
\usepackage{xcolor}
\usepackage{float}

\usepackage{makeidx}
\usepackage{graphicx}
\usepackage{multicol}
\usepackage{tabularx}
\usepackage{enumitem}
\usepackage{longtable}
\usepackage{comment}

\usepackage[hyperfootnotes=false]{hyperref}
\usepackage{verbatim}

\def\titlerunning#1{\gdef\titrun{#1}}
\makeatletter
\def\author#1{\gdef\autrun{\def\and{\unskip, }#1}\gdef\@author{#1}}
\def\address#1{{\def\and{\\\hspace*{18pt}}\renewcommand{\thefootnote}{}%
\footnote {#1}}%
\markboth{\autrun}{\titrun}}
\makeatother
\def\email#1{\hspace*{4pt}{\em e-mail}: #1}

\newcolumntype{b}{>{\centering\arraybackslash}X}
\newcolumntype{s}{>{\centering\arraybackslash\hsize=.5\hsize}X}
\newcolumntype{m}{>{\centering\arraybackslash\hsize=0.9\hsize}X}
\newcolumntype{n}{>{\centering\arraybackslash\hsize=1.1\hsize}X}
\extrafloats{200}
\makeindex

\newtheorem{tm}{Theorem}[section]
\newtheorem{definition}[tm]{Definition}

\newtheorem{corollary}[tm]{Corollary}
\newtheorem{remark}[tm]{Remark}
\newtheorem{prop}[tm]{Proposition}
\newtheorem{lemma}[tm]{Lemma}
\theoremstyle{definition}

\begin{document}

\titlerunning{}
\title{Shrikhande-Raghavarao construction for mixed block designs}

\author{Dean Crnkovi\' c, Ana \v Sumberac and Andrea \v Svob}

\maketitle

\address{D. Crnkovi\'{c}, A. \v Sumberac, A. \v Svob: Faculty of Mathematics, University of Rijeka, Radmile Matej\v{c}i\'c 2, 51000 Rijeka, Croatia;
\email{\{deanc,ana.sumberac,asvob\}@math.uniri.hr}
\and
Corresponding author: A. \v Svob, asvob@math.uniri.hr
}

\begin{abstract}
In 1963, S. S. Shrikhande and D. Raghavarao gave a construction of a $2$-design from a given $2$-design and a resolvable $2$-design. 
On the other hand, in 1998, W. J. Martin introduced the notion of mixed $2$-designs. In this paper, we generalize the construction of Shrikhande and Raghavarao to mixed $2$-designs. Furthermore, we extend the construction to mixed 3-designs and establish necessary and sufficient conditions under which the mixed 2-design obtained by our construction is also a mixed 3-design.
\end{abstract}

\bigskip 

{\bf 2020 Mathematics Subject Classification:} 05B05, 05B30.

{\bf Keywords: }{mixed design, resolvable design, quasi-symmetric design.}

\section{Introduction}\label{intro}

In \cite{shri-ragh}, Shrikhande and Raghavarao presented a construction of a 2-design ${\mathcal{D}}$ having $v_1 k_2$ points from a 2-design ${\mathcal{D}}_1$ with $v_1$ points and a resolvable 2-design ${\mathcal{D}}_2$ with $v_1 k_2$ points, where $k_2$ is the block size from ${\mathcal{D}}_2$. This method of constructing block designs has been applied and studied in a number of papers, for example in \cite{blok-haem, dc-mac2009, jungnickel, stinson, trung}.

Mixed block designs were introduced by Martin (see \cite{martin-mixed}), as a generalization of the notion of $t$-designs. In this paper, we generalize the construction given by Shrikhande and Raghavarao to mixed designs. In addition to a construction of mixed 2-designs, we also consider a construction of mixed 3-designs.

The paper is organised as follows.  In Section \ref{prelim}, we provide the relevant background information. In Section \ref{construction}, we give a generalization of the Shrikhande-Raghavarao construction of 2-designs to mixed designs, and in Section \ref{mixed-3des} a generalization of the Shrikhande-Raghavarao construction to mixed $3$-designs. In Section \ref{conclusion}, we give a conclusion.

\section{Preliminaries}\label{prelim}

In this section, we give basic definitions of $t$-designs, resolvable designs, quasi-symmetric designs, and mixed designs. For further reading on these topics we refer the reader to \cite{design-theory, QSdes-CRC, QSdes-MSS}. We also give the construction of Shrikhande and Raghavarao that will be generalized in this paper. 

A $t$-$(v,k,\lambda)$ \textit{design} is a finite incidence structure \( {\mathcal{D}}=({\mathcal{P},\mathcal{B}},\mathcal{I}) \), where \( {\mathcal{P}} \) and \( {\mathcal{B}} \) are disjoint sets
and \( \mathcal{I}\subseteq {\mathcal{P}}\times {\mathcal{B}} \), with the following properties:
\begin{itemize}
\item [1.]\( |{\mathcal{P}}|=v \);
\item [2.]every element of \( {\mathcal{B}} \) is incident with exactly \( k \)
elements of \( {\mathcal{P}} \); 
\item [3.]every $t$ distinct elements of \( {\mathcal{P}} \) are incident
with exactly
$\lambda$ elements of \nolinebreak ${\mathcal{B}}$.
\end{itemize}
Note that, in order to exclude trivial cases, we assume $v>k \geq t$. The elements of the set $\mathcal{P}$ are called \textit{points} and the elements of the set $\mathcal{B}$ are called \textit{blocks}. In a $2$-$(v, k, \lambda)$
design every point is incident with exactly $r = \lambda \cdot \frac{v-1}{k-1}$ blocks, and $r$ is called the \textit{replication number} of a design. 
The number of blocks of a $t$-design is denoted by $b$. If $b = v$, a $t$-design is called \textit{symmetric}. If $\mathcal{D}$ is a symmetric $t$-$(v, k,\lambda)$ design, then $t \leq 2$.
A $t$-$(v, k, \lambda)$ design is also a $s$-$(v, k, \lambda_s)$ design for any $0 \leq s < t$. 
Let $\mathcal{D} = (\mathcal{P}, \mathcal{B}, \mathcal{I})$ be a $t$-$(v, k, \lambda)$ design. For $0 \leq \mu < k$, $\mu$ is called a \textit{block intersection number} of $\mathcal{D}$ 
if there exist $b_1, b_2 \in \mathcal{B}$ such that $|b_1 \cap b_2| = \mu$. A $t$-design is called
\textit{quasi-symmetric} if it has exactly two block intersection numbers $x$ and $y$, $x < y$. A complement of a quasi-symmetric design is also quasi-symmetric. 
We say that $2$-$(v, k, \lambda)$ design is  \textit{$\alpha$-resolvable} if its blocks can be partitioned in $n$ sets, i.e. \textit{$\alpha$-resolution classes}, of size $\beta$, such that in each of these sets each point occurs exactly $\alpha$ times. It follows:
\begin{enumerate}[label=(\roman*)]
    \item $r=\alpha n$;
    \item $b=\beta  n$;
    \item $v \alpha=k \beta$.
\end{enumerate}
If $\alpha=1$, we say that design is \textit{resolvable}. Resolution classes are in this case called \textit{parallel classes}. It holds: 
\begin{enumerate}[label=(\roman*)]
    \item $n=r$;
    \item $b=\beta n=\beta r$;
    \item $v=k \beta$.
\end{enumerate}

Mixed block designs, introduced by Martin \cite{martin-mixed}, generalize the notion of $t$-designs to incidence structures built from two underlying point sets. Let $V_1$ and $V_2$ be two sets, and let $|V_1| = v_1$, $|V_2|=v_2$. For fixed values $1 \leq k_i<v_i$, let $\Omega_i$ denote a collection of all $k_i$-element subsets of $V_i$, $i=1,2$. Let us refer to the elements of $\Omega_1 \times \Omega_2$ as dominoes. 
A collection $D \subseteq \Omega_1 \times \Omega_2$ is called \textit{mixed $t$-design} with parameters $(v_1, k_1, v_2, k_2, \Lambda)$, where $\Lambda=\{ \lambda_{(j_1, j_2)}| \ j_1+j_2 \leq t\}$, if, for every $(j_1, j_2)$ with $0 \leq j_i \leq k_i$ and $j_1+j_2 \leq t$, and for every pair $(S_1, S_2)$ that satisfies $|S_i|=j_i$,  $S_i \subseteq V_i$, the number of dominoes $(b_1, b_2)$ in $D$ satisfying $S_i \subseteq b_i$, $i=1, 2$, is exactly $\lambda_{(j_1, j_2)}$. 

Let $A_i \subseteq V_i$, $B_i \subseteq V_i$, $i=1, 2$. If $A_i \subseteq B_i \subseteq V_i$, we say that the pair $(B_1, B_2)$ \textit{dominates} the pair $(A_1, A_2)$ or that the pair $(A_1, A_2)$ \textit{is dominated} by the pair $(B_1, B_2)$.

\begin{remark}
In \cite{mish-jimbo}, the authors study balanced bipartite block designs with parameters $v_1$, $v_2$, $b$, $r_1$, $r_2$, $k_1$, $k_2$, $\lambda_{11}$, $\lambda_{22}$, $\lambda_{12}$ denoted by $(V_1, V_2, \mathcal{B})$. These are a specific case of balanced block designs with two different replication numbers studied earlier by Corsten in \cite{corsten}. Balanced bipartite block designs studied in \cite{mish-jimbo} are specific case of mixed $t$-$(v_1, k_1, v_2, k_2, \Lambda)$ designs $D$ for $t=2$ with  $b=|D|=\lambda_{(0,0)}$, $r_1=\lambda_{(1,0)}$, $r_2=\lambda_{(0,1)}$, 
$\lambda_{11}=\lambda_{(2,0)}$, $\lambda_{22}=\lambda_{(0,2)}$ and $\lambda_{12}=\lambda_{(1,1)}$.   
\end{remark}

We now state the construction of Shrikhande and Raghavarao mentioned in Section \ref{intro} that can be found in \cite{shri-ragh}.

\begin{tm} \label{tm-rs}  (S. S. Shrikhande, D. Raghavarao, \cite{shri-ragh}) \\
If there exist a $2$-$(v_1,k_1,\lambda_1)$ design ${\mathcal{D}}_1$ and a resolvable $2$-$(v_2,k_2,\lambda_2)$ design ${\mathcal{D}}_2$, where $v_2=v_1 k_2$, then there exists a $2$-$(v,k,\lambda)$ design ${\mathcal{D}}$ with parameters
$$v=v_1 k_2, k=k_1  k_2, \lambda=  r_1  \lambda_2+ \lambda_1  (r_2-\lambda_2),$$
where $r_i=\frac{\lambda_i (v_i-1)}{k_i-1}$, $i=1,2$.
\end{tm}

The design ${\mathcal{D}}$ obtained from Theorem \ref{tm-rs} does not need to take any special structure from ${\mathcal{D}}_1$ and ${\mathcal{D}}_2$ in general. However, for a suitable choice of the two designs, the resulting design turns out to be quasi-symmetric, as the following example, due to Blokhuis and Haemers (see \cite{blok-haem}), shows.

Let $q$ be a power of 2. If $\mathcal{D}_1$ is any symmetric $2$-$\left(q^2,\frac{q(q-1)}{2},\frac{q(q-2)}{4}\right)$ design, and if ${\mathcal{D}}_2$ is any resolvable $2$-$(q^3,q,1)$ design, Theorem \ref{tm-rs} gives us a construction of a $2$-$\left(q^3,\frac{q^2(q-1)}{2},\frac{q(q^3-q^2-2)}{4}\right)$ design. This was done by Blokhuis and Haemers in \cite{blok-haem} for specific designs. For design ${\mathcal{D}}_1$ they took a symmetric $2$-$\left(q^2,\frac{q(q-1)}{2},\frac{q(q-2)}{4}\right)$ design whose blocks are arcs in $AG(2,q)$, and for design ${\mathcal{D}}_2$ they took a resolvable $2$-$(q^3, q, 1)$ design of lines in $AG(3,q)$. They proved that the resulting $2$-$\left(q^3,\frac{q^2(q-1)}{2},\frac{q(q^3-q^2-2)}{4}\right)$ design is a quasi-symmetric with block intersection numbers 
$\frac{q^2(q-2)}{4}$ and $\frac{q^2(q-1)}{4}$. This design is denoted $\mathcal{D}(q)$ and is referred to as a Blokhuis-Haemers type design.

\section{Shrikhande-Raghavarao construction for mixed designs} \label{construction}

In this section, we generalize the Shrikhande-Raghavarao construction (Theorem \ref{tm-rs}) to mixed designs. Before stating the main result, we give a basic fact about the parameters of a mixed $t$-design, which we will use throughout the paper.

The following lemma can be found in \cite{martin-mixed}.
\begin{lemma} (\cite[Lemma 1.1]{martin-mixed}) \label{lema-parametri}
    Let $D$ be a collection of dominoes such that, for every  $(t_1, t_2)$ with $0 \leq t_i \leq k_i$ and $t_1+t_2=t$, and for every pair $(S_1, S_2)$ with $|S_i|=t_i$ and $S_i \subseteq V_i$, $i=1, 2$, the number of dominoes $(b_1, b_2)$ in $D$ dominating $(S_1, S_2)$ is equal to the constant number $\lambda_{(t_1, t_2)}$. Then $D$ is a mixed $t$-$(v_1, k_1, v_2, k_2, \Lambda)$ design. We have the following:
\begin{enumerate}[label=(\roman*)]
\item $\lambda_{(0, 0)}=|D|$, the total number of dominoes in $D$,
\item for $t_1+t_2 \leq t$ and $0 \leq s_1 \leq t_1$, $0 \leq s_2 \leq t_2$,
        \begin{equation}
				\binom{v_1-s_1}{t_1-s_1} \binom{v_2-s_2}{t_2-s_2} \lambda_{(t_1, t_2)}= \binom{k_1-s_1}{t_1-s_1} \binom{k_2-s_2}{t_2-s_2} \lambda_{(s_1, s_2)} \label{veza-parametri}
				\end{equation}
        \item  $\Lambda$ is entirely determined by $t, v_1, k_1, v_2, k_2$ and $|D|$.
\end{enumerate}
\end{lemma}

\begin{remark} 
Lemma \ref{lema-parametri} tells us that it is sufficient to prove the existence of $\lambda_{(j_1, j_2)}$ for pairs $(j_1, j_2)$ which satisfy $j_1+j_2=t$ because of (\ref{veza-parametri}). 
If $j_1+j_2<t$, $\lambda_{(j_1,j_2)}$ can be calculated from \textit{(ii)}.
\end{remark}

In \cite{martin-mixed}, Martin gives a construction of a mixed $t$-design using two $t$-designs. For $t=2$ we get a specific case of \cite[Example 2]{martin-mixed}. This construction was also given in \cite{sinha} in terms of balanced bipartite block designs. Given $2$-designs $D_1=(\mathcal{P}_1,\mathcal{B}_1,\mathcal{I}_1)$ and $D_2=(\mathcal{P}_2,\mathcal{B}_2,\mathcal{I}_2)$, we write $D_1 \times D_2$ for the collection of dominoes $(b_1, b_2)$ with $b_1 \in \mathcal{B}_1$ and $b_2 \in \mathcal{B}_2$, i.e. $D_1 \times D_2 = \mathcal{B}_1 \times \mathcal{B}_2$. For the sake of completeness, and since we will use this special case repeatedly in what follows, we calculate the parameters $\Lambda$ of $D=D_1\times D_2$ explicitly.

\begin{corollary} \label{ko-produkt-2}
Let $D_i$ be a $2$-$(v_i, k_i, \lambda_i)$ design, $i=1,2$. Further, let $b_i$ denote the number of blocks in $D_i$, and let $r_i$ denote the replication number of $D_i$, $i=1,2$. 
Then $D=D_1 \times D_2$ is a mixed $2$-$(v_1, k_1, v_2, k_2, \Lambda)$ design, with
\begin{align*}
\lambda_{(0,0)}&=b_1 \cdot b_2, & \lambda_{(1,0)}&=r_1 \cdot b_2,\\
\lambda_{(0,1)}&=b_1 \cdot r_2, & \lambda_{(1,1)}&=r_1 \cdot r_2,\\
\lambda_{(2,0)}&=\lambda_1 \cdot b_2, & \lambda_{(0,2)}&=b_1 \cdot \lambda_2.
\end{align*}
\end{corollary}

\begin{proof}
By \cite[Example 2]{martin-mixed}, if $D_i$ is a $t_i$-$(v_i,k_i,\lambda_i)$ design, $i=1,2$, then $D=D_1\times D_2$ is a mixed $t$-design with $t=\min(t_1,t_2)$, and for $j_1+j_2\leq t$, $D$ has exactly $\lambda_{(j_1,j_2)}=\mu_{j_1}\nu_{j_2}$ dominoes dominating any pair $(S_1,S_2)$ with $|S_i|=j_i$, where $\mu_j$ (respectively $\nu_j$) denotes the number of blocks of $D_1$ (respectively $D_2$) containing a fixed $j$-set. Taking $t_1=t_2=2$, we have $\mu_0=b_1$, $\mu_1=r_1$, $\mu_2=\lambda_1$, and in the same way $\nu_0=b_2$, $\nu_1=r_2$, $\nu_2=\lambda_2$, which gives the values of $\Lambda$.
\end{proof}

In \cite[Example 3]{martin-mixed}, Martin gives a construction of a mixed $2$-design from two $\alpha$-resolvable $2$-designs having the same number of resolution classes. Below we give all parameters of the resulting mixed design.

\begin{corollary} \label{ko-rjesivi-2.1}
Let $D_i '$  be a $\alpha_i$-resolvable $2$-$(v_i ', k_i ', \lambda_i ')$ design, $i=1,2$. Further, let $b_i '$ denote the number of blocks in $D_i '$ and let $r_i '$ denote the replication number of $D_i '$, $i=1,2$.  Assume that $D_1 '$ and $D_2 '$ have the same number of $\alpha_i$-resolution classes and denote this number with $n$, where $n=\frac{\lambda_1 ' (v_1 ' - 1)}{\alpha_1(k_1 ' -1)}=\frac{\lambda_2 ' (v_2 ' - 1)}{\alpha_2(k_2 ' -1)}$. Now establish a bijection between the corresponding classes of $D_1 '$ and $D_2 '$, say $C_i \leftrightarrow K_i$. 
Then $D'= \bigcup_{i} C_i \times K_i$ is a mixed $2$-$(v_1 ', k_1 ', v_2 ', k_2 ', \Lambda ')$ design with
\begin{equation}
\begin{split}
\lambda_{(0,0)} '&= \frac{v_1 ' \cdot \alpha_1}{k_1 '} \cdot \frac{v_2 ' \cdot \alpha_2}{k_2 '} \cdot n =\frac{b_1 ' \cdot b_2 '}{n},\\
 \lambda_{(1,0)} '&=\alpha_1 \cdot \frac{v_2 ' \cdot \alpha_2}{k_2 '} \cdot n =\alpha_1 \cdot b_2 ',\\
\lambda_{(0,1)} '&=\alpha_2 \cdot \frac{v_1 ' \cdot \alpha_1}{k_1 '} \cdot n =\alpha_2 \cdot b_1 ',\\
\lambda_{(1,1)} '&=\alpha_1 \cdot r_2 ' =\alpha_2 \cdot r_1 ' = n \alpha_1 \alpha_2=\frac{r_1 ' \cdot r_2 '}{n}, \\
\lambda_{(2,0)} '&=\lambda_1 '\cdot \frac{v_2 ' \alpha_2}{k_2 '}=\lambda_1 ' \cdot\frac{b_2 '}{n},\\
 \lambda_{(0,2)} '&=\frac{v_1 ' \alpha_1}{k_1 '} \cdot \lambda_2 '=\frac{b_1 '}{n} \cdot \lambda_2 '.
 \nonumber
\end{split}
\end{equation}
\end{corollary}

\begin{proof}
Fix $j_1,j_2\in\{0,1,2\}$ with $j_1+j_2\leq 2$ and a pair $(S_1,S_2)$, $S_i\subseteq V_i'$, $|S_i|=j_i$. Since $D_1'$ is $\alpha_1$-resolvable and $D_2'$ is $\alpha_2$-resolvable with a fixed bijection $C_i\leftrightarrow K_i$ between their $n$ resolution classes, every domino of $D'$ counted by $\lambda_{(j_1,j_2)}'$ arises from a class $C_i\leftrightarrow K_i$ in which some block contains $S_1$ and some block contains $S_2$. Within a single class $C_i$ (a $1$-$(v_1',k_1',\alpha_1)$ design), $S_1$ is contained in $\alpha_1$ blocks if $j_1=1$, in $\frac{v_1'\alpha_1}{k_1'}=\beta_1$ blocks if $j_1=0$, and, using that $D_1'$ is a $2$-$(v_1',k_1',\lambda_1')$ design, in $\lambda_1'$ blocks of $D_1'$  if $j_1=2$. Analogous counts hold for $S_2$. For $j_i=2$, the number of blocks containing $S_i$ may vary
among the resolution classes, but their total number is $\lambda'_i$.

Multiplying the counts within a class and summing over the $n$ classes, gives exactly the stated values of $\lambda_{(0,0)}'$, $\lambda_{(1,0)}'$, $\lambda_{(0,1)}'$, $\lambda_{(1,1)}'$, $\lambda_{(2,0)}'$ and $\lambda_{(0,2)}'$, using $b_i'=\beta_i n$ and $r_i'=\alpha_i n$.
\end{proof}

A special case of Corollary \ref{ko-rjesivi-2.1} for $\alpha _1=\alpha _2 =1$ is given in the following corollary.

\begin{corollary} \label{ko-rjesivi-2}
Let $D_i '$ be a resolvable $2$-$(v_i ', k_i ', \lambda_i ')$ design, $i=1,2$. Assume that $D_1 '$ and $D_2 '$ have the same number of parallel classes, denoted with $n$, where  
$n=\frac{\lambda_1 ' (v_1 ' - 1)}{k_1 ' -1}=\frac{\lambda_2 ' (v_2 ' - 1)}{k_2 ' -1}$. Let a bijection be given between the corresponding classes of $D_1 '$ and $D_2 '$, say $C_i \leftrightarrow K_i$. Then $D'= \bigcup_{i} C_i \times K_i$ is a mixed $2$-$(v_1 ', k_1 ', v_2 ', k_2 ', \Lambda ')$ design with
\begin{align*}
 \lambda_{(0,0)} '&=\frac{v_1 '}{k_1 '} \cdot \frac{v_2 ' }{k_2 '} \cdot n=\frac{b_1 ' \cdot b_2 '}{n}, & 
\lambda_{(1,0)} '&=1 \cdot \frac{v_2 '}{k_2 '} \cdot n =b_2 ',\\
\lambda_{(0,1)} '&=\frac{v_1 '}{k_1 '} \cdot 1 \cdot n =b_1 ', & 
\lambda_{(1,1)} '&=r_1 '=r_2 ' =n,\\
\lambda_{(2,0)} '&=\lambda_1 '\cdot \frac{v_2 '}{k_2 '}=\lambda_1 ' \cdot\frac{b_2 '}{n}, & 
\lambda_{(0,2)} '&=\frac{v_1 '}{k_1 '} \cdot \lambda_2 '=\frac{b_1 '}{n} \cdot \lambda_2 '.
\end{align*}
\end{corollary}

\begin{proof}
 It is sufficient to prove the terms for the parameters $\lambda_{(1,1)} '$ and $\lambda_{(2,0)} '$. Since $D_1 '$ is resolvable, each point of $D_1 '$ occurs in each of the $r_1 '=n$ classes exactly once, and similarly each point of $D_2 '$ occurs in each of the $r_2 '=n$ classes exactly once, so the term for $\lambda_{(1,1)} '$ follows. Furthermore, each two points from $D_1 '$ are incident with $\lambda_1 '$ joint blocks, each of which lies in a different parallel class, since $D_1 '$ is resolvable. Since $D_2 '$ is also resolvable, in each of its parallel classes the number of blocks is exactly $\frac{v_2 '}{k_2 '}=\frac{b_2 '}{n}$, so the term for $\lambda_{(2,0)} '$ follows.   
\end{proof}

We are now ready to state our main result, a generalization of the Shrikhande-Raghavarao construction (Theorem \ref{tm-rs}) to mixed $2$-designs.

\begin{tm} \label{tm-2}
Let $D$ be a mixed $2$-$(v_1, k_1, v_2, k_2, \Lambda)$ design constructed as in Corollary \ref{ko-produkt-2}, and
let $D'$ be a mixed $2$-$(v_1 ', k_1 ', v_2 ', k_2 ', \Lambda')$ design constructed as in Corollary \ref{ko-rjesivi-2}. Assume that $v_i ' = v_i \cdot k_i'$, $i=1, 2$. Then there exists a $2$-$(v_1 '', k_1 '', v_2 '', k_2 '', \Lambda '')$ mixed design $D''$, with 
   \begin{equation}\label{teo-parametri}
    \begin{split}
             \lambda_{(0,0)} ''&= b_1 \cdot b_2 \cdot n, \\
        \lambda_{(1,0)} ''&=r_1 \cdot b_2 \cdot n, \\
        \lambda_{(0,1)} ''&=b_1 \cdot r_2 \cdot n, \\
        \lambda_{(1,1)} ''&= r_1 \cdot r_2 \cdot n, \\
        \lambda_{(2,0)} ''&=\lambda_1 ' \cdot r_1 \cdot b_2 + (n-\lambda_1') \cdot \lambda_1 \cdot b_2 , \\
        \lambda_{(0,2)} ''&=\lambda_2 ' \cdot r_2 \cdot b_1 + (n-\lambda_2') \cdot \lambda_2 \cdot b_1.        
    \end{split}
    \end{equation}
It holds that $v_i ''=v_i ' $, $ k_i ''=k_i \cdot k_i '$, $i=1,2$.
\end{tm}

\begin{proof} 
Let us denote the dominoes of $D'$ by
$$\{ \; (x_{i,j},  y_{i,l}) \; | \; 1 \leq i \leq n,\; 1 \leq j \leq v_1, \; 1 \leq l \leq v_2 \;\},$$
where $x_{i,j}$ is the $j$-th block in the $i$-th parallel class $C_i$ of $D_1 '$, and $y_{i,l}$ is the $l$-th block in the $i$-th parallel class $K_i$ of $D_2 '$. 

Let us denote the dominoes of $D$ by  
$$\{\; (\{P_{j_1}, P_{j_2}, \dots, P_{j_{k_1}} \}, \{Q_{l_1}, Q_{l_2}, \dots, Q_{l_{k_2}}\}) \; |\;  j=1, 2, \dots, b_1, \; l=1, 2, \dots, b_2 \; \}.$$ 

Let $V_i ''=V_i '$. It follows that $|V_i''|=v_i '=v_i \cdot k_i'$, $i=1, 2$.
From each pair of parallel classes $C_i$ and $K_i$ we construct $b_1 \cdot b_2$ dominoes of $D''$:
$$\left( \left( x_{i,j_1} \cup x_{i,j_2} \cup \dots \cup x_{i,j_{k_1}}\right), \left(  y_{i,l_1} \cup y_{i,l_2} \cup \dots \cup y_{i,l_{k_2}}\right) \right),$$
$j=1, 2, \dots, b_1$, $l=1, 2, \dots, b_2.$ We conclude that each domino of $D''$ is an ordered pair of blocks of sizes $k_1 ''=k_1 k_1 '$ and $k_2 ''=k_2  k_2 '$. Since $1 \leq k_i <v_i$ and $v_i k_i'=v_i'$, it follows that $1 \leq k_i k_i'<v_ik_i'=v_i'$, $i=1, 2$.

Let us show that (\ref{teo-parametri}) holds. Firstly, we can see that the number of all dominoes in $D''$ is equal to $\lambda_{(0,0)}''$, since each domino dominates the pair $(\varnothing,\varnothing)$. Since each pair of parallel classes $C_i$ and $K_i$ constructs $b_1 \cdot b_2$ dominoes, and we have $n$ pairs of classes, we have $\lambda_{(0,0)} ''= b_1 \cdot b_2 \cdot n$.

Furthermore, $\lambda_{(1,0)}''$ will be the number of dominoes in $D''$ which dominate the ordered pair $(\{*\},\varnothing)$, $*$ being some fixed point in $D_1 '$. We look at the pair of parallel classes $C_i$ and $K_i$, i.e. its associated dominoes
$\left( \left( x_{i,j_1} \cup x_{i,j_2} \cup \dots \cup x_{i,j_{k_1}}\right), \left(  y_{i,l_1} \cup y_{i,l_2} \cup \dots \cup y_{i,l_{k_2}}\right) \right)$. Since $\varnothing \subseteq \left(  y_{i,l_1} \cup y_{i,l_2} \cup \dots \cup y_{i,l_{k_2}}\right)$ for every choice of indices, all that remains is to see how many sets of the form  $\left( x_{i,j_1} \cup x_{i,j_2} \cup \dots \cup x_{i,j_{k_1}}\right)$ contain the point $*$. Since the indices $j_1, j_2, \dots, j_{k_1}$ are formed based on the blocks $\{ P_{j_1}, P_{j_2}, \dots, P_{j_{k_1}} \}$ of $D_1$, the point $*$ will occur $r_1$ times, so together $r_1 \cdot b_2$ dominoes in the $i$-th class will dominate the ordered pair $(\{*\},\varnothing)$. In total, we have $n$ classes, so $r_1 \cdot b_2 \cdot n$ dominoes will dominate the pair. Similarly, one can prove that $\lambda_{(0,1)} ''=b_1 \cdot r_2 \cdot n$.

Using similar considerations as for the previous parameters, we get that the number of dominoes in $D''$ dominating the pair $(\{*\},\{\#\})$, $*$ and $\#$ being fixed points in $D_1 '$ and $D_2 '$ respectively, will in each class be $r_1 \cdot r_2$. Since there are $n$ classes, we get $\lambda_{(1,1)} ''=r_1 \cdot r_2 \cdot n$.

Let us show that $\lambda_{(2,0)} ''=\lambda_1 ' \cdot r_1 \cdot b_2 + (n-\lambda_1') \cdot \lambda_1 \cdot b_2$. We need to count dominoes which dominate the ordered pair $(\{*,\#\},\varnothing)$, $*$ and $\#$ being some fixed points of $D_1 '$. In the design $D_1 '$, the points $*$ and $\#$ are incident with $\lambda_1 '$ joint blocks. Since the design $D_1 '$ is resolvable, the classes partition the point set, so in the remaining $n-\lambda_1 '$ classes, the points $*$ and $\#$ will occur in different blocks. 

Firstly, we look at the classes in which these fixed points are incident with the same block, say block $x_{i,j}$. It follows that the number of dominoes dominating the pair $(\{*,\#\},\varnothing)$ will be equal to the product of the number of unions in which the block  $x_{i,j}$ occurs and the number $b_2$, since $\varnothing$ is a subset of every set. Furthermore, the indexing implies that the block $x_{i,j}$ will occur in as many unions as there are blocks in which the point $P_j$ appears in the design $D_1$, i.e. $r_1$. We get $r_1 \cdot b_2$, and since there are $\lambda_1'$ such classes, we get $\lambda_1 ' \cdot r_1 \cdot b_2$.

Let us now look at the second case, i.e. the case in which the fixed points $*$ and $\#$ are in different blocks, say $* \in x_{i,j}$ and $ \# \in x_{i,j'}$. We are counting in how many dominoes both said blocks occur together in the union. The indexing  tells us that this will be equal to the number of blocks in $D_1$ containing the points $P_j$ and $P_{j'}$, i.e. $\lambda_1$. Since $\varnothing$ is a subset of every set and there are $n-\lambda_1 '$ such classes, we get $(n-\lambda_1 ') \cdot \lambda_1 \cdot b_2$. 

Finally, since either the first or the second case always occurs, we have $\lambda_{(2,0)} ''=\lambda_1 ' \cdot r_1 \cdot b_2 + (n-\lambda_1') \cdot \lambda_1 \cdot b_2$ as the number of dominoes dominating the pair $(\{*,\#\},\varnothing)$.

Similarly, we have $\lambda_{(0,2)} ''=\lambda_2 ' \cdot r_2 \cdot b_1 + (n-\lambda_2') \cdot \lambda_2 \cdot b_1$, which concludes the proof.
\end{proof}

\subsection{Resolvable mixed design}

In this subsection, we introduce the notion of resolvable mixed designs, generalizing the classical notion of $\alpha$-resolvable $2$-designs introduced in Section \ref{prelim}. 

\begin{definition}
We say that a mixed $t$-$(v_1,k_1,v_2,k_2,\Lambda)$ design $D$ is \textit{$\alpha$-resolvable} if its dominoes can be partitioned into $n$ sets $D_1, \dots, D_n$, called \textit{$\alpha$-resolution classes}, such that, for every pair of points $(x,y)$ with $x \in V_1$, $y \in V_2$, exactly $\alpha$ dominoes of each class $D_i$ dominate $(x,y)$. If $\alpha=1$, we say that $D$ is \textit{resolvable}.
\end{definition}

\begin{lemma} \label{nap-resolvable-param}
Let $D$ be an $\alpha$-resolvable mixed $t$-$(v_1,k_1,v_2,k_2,\Lambda)$ design with $n$ $\alpha$-resolution classes $D_1,\dots,D_n$. Then all classes have the same size
$$\beta=\frac{v_1 \cdot v_2 \cdot \alpha}{k_1\cdot k_2},$$
and it follows:
\begin{itemize}
    \item [(i)] $\lambda_{(1, 1)}=\alpha \cdot n$,
    \item [(ii)] $\lambda_{(0, 0)}=\beta  \cdot n$,
\end{itemize}
In particular, if $\alpha=1$, we have $\lambda_{(1,1)}=n$, $\lambda_{(0,0)}=\beta \cdot n = \beta \cdot \lambda_{(1,1)}$, and $v_1\cdot v_2=k_1\cdot k_2\cdot \beta$.
\end{lemma}

\begin{proof}
Let us fix a class $D_i$ and let us count the dominated pairs of points within $D_i$ in two ways. Each domino of $D_i$ dominates exactly $k_1\cdot k_2$ pairs $(x,y)\in V_1\times V_2$, so in total we have $|D_i|\cdot k_1\cdot k_2$ dominated pairs of points within $D_i$. On the other hand, each of the $v_1 \cdot v_2$ pairs $(x,y)$ is dominated by exactly $\alpha$ dominoes of $D_i$, so we have $v_1\cdot v_2\cdot \alpha$. Hence $|D_i| = \displaystyle\frac{v_1v_2\alpha}{k_1k_2}=\beta,$
which does not depend on $i$. This proves that all classes have the same size $\beta$.

Since the classes partition $D$, we have $\lambda_{(0,0)}=|D|=\sum_{i=1}^n |D_i| = \beta \cdot n$, which gives (ii).

Finally, since every pair $(x,y)$ is dominated by exactly $\lambda_{(1,1)}$ dominoes in $D$ in total, and by exactly $\alpha$ dominoes in each of the $n$ classes, we get $\lambda_{(1,1)}=\alpha \cdot n$, which gives (i).
\end{proof}

In the following corollary, we use the same notation as in Theorem \ref{tm-2}.

\begin{corollary}\label{kor1}
A mixed $2$-design $D''$ constructed in Theorem \ref{tm-2} is $(r_1 r_2)$-resolvable.
\end{corollary}

\begin{proof}
By construction, the dominoes of $D''$ are already partitioned into $n=r_1 '=r_2 '$ sets $D_1'',\dots, D_n''$, each of size $b_1 \cdot b_2$, according to which pair of parallel classes $C_i, K_i$ they arise from. Fix an arbitrary class $D_i''$ and an arbitrary pair $(*, \#) \in V_1'' \times V_2''$. We count the dominoes of $D_i''$ dominating $(*,\#)$.

Since $C_i$ is a parallel class of $D_1'$, it partitions $V_1'$, so $*$ lies in a unique block $x_{i,j}$ of $C_i$. Similarly $\#$ lies in a unique block $y_{i,l}$ of $K_i$. A domino of $D_i''$ dominates $(*,\#)$ exactly when its first coordinate is a union containing $x_{i,j}$ and its second coordinate is a union containing $y_{i,l}$. As in the proof of Theorem \ref{tm-2}, the number of unions (over blocks of $D_1$) containing $x_{i,j}$ equals the number of blocks of $D_1$ containing the corresponding point $P_j$, i.e.\ $r_1$. Similarly, the number of unions containing $y_{i,l}$ is $r_2$. Hence, exactly $r_1 \cdot r_2$ dominoes of $D_i''$ dominate $(*,\#)$. Since $(*,\#)$ and $D_i''$ were arbitrary, $D''$ is $(r_1 r_2)$-resolvable.
\end{proof}

\begin{corollary}\label{kor2}
If a mixed $2$-design $D$ in Theorem \ref{tm-2} is resolvable, then the mixed $2$-design $D''$ constructed in Theorem \ref{tm-2} is also resolvable.
\end{corollary}

\begin{proof}
Since design $D$ is resolvable, each of its parallel classes induces a parallel class of design $D''$.
\end{proof}

\subsection{Quasi-symmetric mixed designs}

In \cite{martin-mixed}, Martin introduces quasi-symmetric mixed designs. Here we give a definition of quasi-symmetric mixed designs expressed in a different way than in \cite{martin-mixed}.

\begin{definition}
Let $D$ be a mixed $t$-design. We say that a pair $(h_1, h_2) \neq (0, 0)$ is a \textit{domino intersection pair} of $D$ if there exist dominoes $(b_1, b_2), (c_1, c_2) \in D$, 
$(b_1, b_2) \neq (c_1, c_2)$, with $|b_1 \cap c_1|=k_1-h_1$ and $|b_2 \cap c_2|=k_2-h_2$. The \textit{degree} of a mixed design $D$ is the number $s$ of different domino intersection pairs in $D$. We say that a mixed design $D$ is \textit{quasi-symmetric} if $D$ has degree $2$.
\end{definition}

In this subsection, we study a natural mixed-design analogue of the Blokhuis-Haemers construction of quasi-symmetric $2$-designs \cite{blok-haem}, and show that, in contrast to the classical case, it does not yield a quasi-symmetric mixed design.

Let $q$ be a power of $2$. Since the mixed design $D'$ in Corollary \ref{ko-rjesivi-2} is built from two resolvable $2$-designs $D_1', D_2'$ having the same number of parallel classes, a number depending only on the parameters $(v,k,\lambda)$, it suffices, for each $i=1,2$, to take $D_i'$ to be a resolvable $2$-$(q^3,q,1)$ design. As in the Blokhuis-Haemers construction, we take $D_i'$ to be the design of lines in $AG(3,q)$. Since $v_i'=v_i\cdot k_i'$, $i=1,2$, it follows that the designs $D_1,D_2$ in Corollary \ref{ko-produkt-2} must each have $q^2$ points. As in \cite{blok-haem}, we take $D_i$, $i=1,2$, to be the symmetric $2$-$\left(q^2,\frac{q(q-1)}{2},\frac{q(q-2)}{4}\right)$ design of arcs in $AG(2,q)$.

\begin{remark}
A similar procedure to the one used by Blokhuis and Haemers shows that the resulting mixed design has degree eight, i.e., it is not a quasi-symmetric mixed design. See Proposition \ref{BH-mixed}.
\end{remark}

\begin{prop}\label{BH-mixed}
Let $q$ be a power of $2$, and let $D''$ be the mixed design obtained as in the construction given above, i.e. from the two copies of the design of lines in $AG(3,q)$ (playing the roles of $D_1'$ and $D_2'$) and two copies of the Blokhuis-Haemers arc design in $AG(2,q)$ (playing the roles of $D_1$ and $D_2$). Then $D''$ has degree eight, and it is not quasi-symmetric.
\end{prop}

\begin{proof}
In order to determine the degree of $D''$, we count distinct domino intersection pairs in $D''$. Let us take arbitrary dominoes $(b_1, b_2), (c_1, c_2) \in D''$ in such a way, that $(b_1, b_2) \neq (c_1, c_2)$. The following cases can occur:

\begin{itemize}
\item [(i)] If $b_1=c_1$ and $b_2 \neq c_2$, then $|b_1 \cap c_1|=k_1 ''=\frac{q^2(q-1)}{2}$. Applying Shrikhande-Raghavarao construction and \cite[Theorem 2]{blok-haem} to designs $D_2$ and $D_2'$, we obtain the following:
$$|b_2 \cap c_2|=k_2 ''-\frac{q^2(q-1)}{4}=\frac{q^2(q-1)}{4} \quad \text{or} \quad |b_2 \cap c_2|=k_2 ''-\frac{q^2(q-2)}{4}=\frac{q^3}{4}.$$

\item [(ii)] If $b_2=c_2$ and $b_1 \neq c_1$, then $|b_2 \cap c_2|=k_2 ''=\frac{q^2(q-1)}{2}$ and $|b_1 \cap c_1|$ follows analogously as in the case (i).

\item [(iii)] If $b_1 \neq c_1$ and $b_2 \neq c_2$, then $|b_1 \cap c_1|$ and $|b_2 \cap c_2|$ are equal to $\frac{q^2(q-1)}{4}$ or $\frac{q^3}{4}$, which follows analogously as in the case (i).
\end{itemize}

Taking all above into account, we get the following different domino intersection pairs
$$\left(0, \frac{q^2(q-1)}{4}\right), \left(0, \frac{q^3}{4}\right), \left(\frac{q^2(q-1)}{4}, 0\right), \left(\frac{q^3}{4}, 0\right), $$
$$\left(\frac{q^2(q-1)}{4}, \frac{q^3}{4}\right), \left(\frac{q^3}{4}, \frac{q^2(q-1)}{4}\right), \left( \frac{q^2(q-1)}{4}, \frac{q^2(q-1)}{4}\right),  \left(\frac{q^3}{4},  \frac{q^3}{4}\right). $$
It follows that the degree is equal to eight.
\end{proof}

\section{Mixed 3-designs} \label{mixed-3des}

In this section, we extend the constructions of Corollaries \ref{ko-produkt-2} and \ref{ko-rjesivi-2} from mixed $2$-designs to mixed $3$-designs, and state a generalization of the Shrikhande-Raghavarao construction to mixed $3$-designs. From Lemma \ref{lema-parametri} it follows that each mixed $3$-$(v_1,k_1,v_2,k_2,\Lambda)$ design, $\Lambda=\{ \lambda_{(i,j)}| \ i+j \leq 3\}$, is also mixed $2$-$(v_1,k_1,v_2,k_2,\overline{\Lambda})$ design, where $\overline{\Lambda}=\{\lambda_{(i,j)} \in \Lambda | \ i+j \leq 2\}$. 

\begin{remark}
In \cite{corsten, mish-jimbo, sinha} the authors study more generalised definition of mixed $2$-designs, using different terms. However, none of those papers study mixed $t$-designs, for $t\ge 3$.
\end{remark}

The proofs of Corollaries \ref{ko-produkt-3} and \ref{ko-rjesivi-3} follows the same argument as the proof of Corollary \ref{ko-produkt-2}, and respectively, Corollary \ref{ko-rjesivi-2}, with $t=3$ in place of $t=2$. 

\begin{corollary} \label{ko-produkt-3}
Let $D_i$ be a $3$-$(v_i, k_i, \lambda_i)$ design, $i=1,2$. Further, let $D=D_1 \times D_2$. Then $D$ is a mixed $3$-$(v_1, k_1, v_2, k_2, \Lambda)$ design, with
\begin{align*}
\lambda_{(0,0)}&=b_1 \cdot b_2, & \lambda_{(1,0)}&=r_1 \cdot b_2,\\
\lambda_{(0,1)}&=b_1 \cdot r_2, & \lambda_{(1,1)}&=r_1 \cdot r_2,\\
\lambda_{(2,0)}&=\lambda_1 \cdot \frac{v_1-2}{k_1-2} \cdot b_2,  & \lambda_{(0,2)}&=b_1 \cdot \lambda_2 \cdot \frac{v_2-2}{k_2-2}, \\
\lambda_{(1,2)}&=r_1 \cdot \lambda_2 \cdot \frac{v_2-2}{k_2-2}, & \lambda_{(2,1)}&=\lambda_1 \cdot \frac{v_1-2}{k_1-2} \cdot r_2, \\
\lambda_{(3,0)}&=\lambda_1 \cdot b_2, &\lambda_{(0,3)}&=b_1 \cdot \lambda_2. 
\end{align*}
\end{corollary}

\begin{corollary} \label{ko-rjesivi-3}
Let $D_i '$ be a resolvable $3$-$(v_i ', k_i ', \lambda_i ')$ design, $i=1,2$. Assume that $D_1 '$ and $D_2 '$ have the same number of parallel classes, denoted by $n$, where
$$n=\lambda_1 '  \cdot \frac{(v_1 ' -1)(v_1 ' -2)}{(k_1 ' -1)(k_1 ' -2)}= \lambda_2 ' \cdot \frac{(v_2 ' -1)(v_2 ' -2)}{(k_2 ' -1)(k_2 ' -2)}.$$ 
Let a bijection be given between the corresponding classes of $D_1 '$ and $D_2 '$, say $C_i \leftrightarrow K_i$. 
Then $D'= \bigcup_{i} C_i \times K_i$ is a mixed $3$-$(v_1 ', k_1 ', v_2 ', k_2 ', \Lambda ')$ design, with
\begin{align*}
\lambda_{(0,0)} '&=\frac{v_1 '}{k_1 '} \cdot \frac{v_2 ' }{k_2 '} \cdot n=\frac{b_1 ' \cdot b_2 '}{n}, & \lambda_{(1,0)} '&=1 \cdot \frac{v_2 '}{k_2 '} \cdot n =b_2 ',\\
\lambda_{(0,1)} '&=\frac{v_1 '}{k_1 '} \cdot 1 \cdot n =b_1 ', &\lambda_{(1,1)} '&=r_1 '=r_2 ' =n,\\
 \lambda_{(2,0)} '&=\lambda_1 '\cdot \frac{v_1'-2}{k_1'-2} \cdot \frac{v_2 '}{k_2 '}=\lambda_1 ' \cdot \frac{v_1 ' -2}{k_1 ' -2} \cdot\frac{b_2 '}{n}, & \lambda_{(0,2)} '&=\frac{v_1 '}{k_1 '} \cdot \lambda_2 ' \cdot \frac{v_2' - 2}{k_2 ' -2}=\frac{b_1 '}{n} \cdot \lambda_2 ' \cdot \frac{v_2 ' -2}{k_2 ' -2}, \\
 \lambda_{(1,2)} '&=\lambda_2 ' \cdot \frac{v_2 '-2}{k_2 '-2}, & \lambda_{(2,1)} '&=\lambda_1 ' \cdot \frac{v_1 '-2}{k_1 '-2},\\
 \lambda_{(3,0)} '&=\lambda_1 ' \cdot \frac{v_2 '}{k_2 '}=\lambda_1 ' \cdot  \frac{b_2 '}{n}, & \lambda_{(0,3)} '&=\frac{v_1 '}{k_1 '} \cdot \lambda_2 '=\frac{b_1 ' }{n} \cdot \lambda_2 '.
\end{align*}
\end{corollary}

We are now ready to state a generalization of the Shrikhande-Raghavarao construction to mixed $3$-designs, analogous to Theorem \ref{tm-2} for mixed $2$-designs. Since every $3$-$(v,k,\lambda)$ design is also a $2$-$(v,k,\overline{\lambda})$ design, we write $\overline{\lambda}$ for the corresponding parameter of the underlying $2$-design.

\begin{tm} \label{tm-3}
   Let $D$ be mixed $3$-$(v_1, k_1, v_2, k_2, \Lambda)$ design constructed in
Corollary~\ref{ko-produkt-3}. Let $D'$ be mixed $3$-$(v_1 ', k_1 ', v_2 ', k_2 ', \Lambda')$ design constructed in Corollary~\ref{ko-rjesivi-3}. Assume that $v_i ' = v_i \cdot k_i'$, $i=1, 2$. Then there exists a mixed $3$-$(v_1'',k_1'',v_2'',k_2'',\Lambda'')$ design $D''$ with
 
\begin{equation}
 \begin{split}
      \lambda_{(0,0)} ''&= b_1 \cdot b_2 \cdot n, \\
        \lambda_{(1,0)} ''&=r_1 \cdot b_2 \cdot n, \\
        \lambda_{(0,1)} ''&=b_1 \cdot r_2 \cdot n, \\
        \lambda_{(1,1)} ''&= r_1 \cdot r_2 \cdot n, \\
        \lambda_{(2,0)} ''&=\overline{\lambda_1 '} \cdot r_1 \cdot b_2 + (n-\overline{\lambda_1'}) \cdot \overline{\lambda_1} \cdot b_2 , \\
        \lambda_{(0,2)} ''&=\overline{\lambda_2 '} \cdot r_2 \cdot b_1 + (n-\overline{\lambda_2'}) \cdot \overline{\lambda_2} \cdot b_1, \\
         \lambda_{(1,2)} ''&=\overline{\lambda_2 '} \cdot r_1 \cdot r_2 + (n-\overline{\lambda_2'}) \cdot \overline{\lambda_2} \cdot r_1 , \\
        \lambda_{(2,1)} ''&=\overline{\lambda_1 '} \cdot r_2 \cdot r_1 + (n-\overline{\lambda_1'}) \cdot \overline{\lambda_1} \cdot r_2, \\
         \lambda_{(3,0)} ''&=\lambda_1 ' \cdot r_1 \cdot b_2 + 3(\overline{\lambda_1 '}-\lambda_1 ' )\cdot \overline{\lambda_1}\cdot b_2+(r_1 ' - \lambda_1 ' -3(\overline{\lambda_1'}-\lambda_1 '))\cdot \lambda_1 \cdot b_2, \\
        \lambda_{(0,3)} ''&=\lambda_2 ' \cdot r_2 \cdot b_1 + 3(\overline{\lambda_2 '}-\lambda_2 ' )\cdot \overline{\lambda_2}\cdot b_1+(r_2 ' - \lambda_2 ' -3(\overline{\lambda_2'}-\lambda_2'))\cdot \lambda_2 \cdot b_1, 
            \nonumber         
    \end{split}
    \end{equation}
 where $\overline{\lambda_i}=\lambda_i \cdot \frac{v_i-2}{k_i-2}$, $\overline{\lambda_i '}=\lambda_i ' \cdot \frac{v_i '-2}{k_i '-2}$, $i=1,2$.

It holds that $v_i ''=v_i ' $, $ k_i ''=k_i \cdot k_i '$, $i=1,2$.
\end{tm}

\begin{proof}
The construction of $D''$ is identical to that in the proof of Theorem~\ref{tm-2}. Hence, the parameters
$\lambda_{(0,0)}'', \lambda_{(1,0)}'', \lambda_{(0,1)}'', \lambda_{(1,1)}'', \lambda_{(2,0)}'',
\text{ and } \lambda_{(0,2)}''$ are obtained exactly as in Theorem~\ref{tm-2}, replacing the parameters
$\lambda_i$ and $\lambda_i'$ by the corresponding parameters $\overline{\lambda_i}$ and $\overline{\lambda_i'}$ of the underlying mixed $2$-designs. It remains to determine the parameters $\lambda_{(1,2)}''$, $\lambda_{(2,1)}''$, $\lambda_{(3,0)}''$
and $\lambda_{(0,3)}''$.

Let us determine $\lambda_{(1,2)}''$. Thus we count the dominoes of $D''$
dominating the ordered pair $(\{*\},\{\#,+\})$, where $*$ is a fixed point
of $D_1'$ and $\#$, $+$ are fixed points of $D_2'$. Since $D_2'$ is a $3$-design, the points $\#$ and $+$ are contained together in exactly $\overline{\lambda_2'}$ blocks. As $D_2'$ is resolvable, these
blocks belong to distinct parallel classes, so in the remaining $n-\overline{\lambda_2'}$ parallel classes the points $\#$ and $+$ lie in different blocks.

First suppose that the points $\#$ and $+$ are contained in a common block $y_{i,l}$ of a parallel class. By the construction, the block $y_{i,l}$ appears in exactly $r_2$ unions, while the fixed point $*$ is contained in exactly $r_1$ unions of the first coordinate. Hence, this class gives
$r_1r_2$ dominoes dominating $(\{*\},\{\#,+\})$. Since there are $\overline{\lambda_2'}$ such parallel classes, they give $\overline{\lambda_2'}\,r_1r_2$ dominoes in total.

Now, let us consider the case where the points $\#$ and $+$ lie in different blocks of the same parallel class, say $\#\in y_{i,l}$ and $+\in y_{i,l'}$. We need to count the dominoes whose second coordinate contains both $y_{i,l}$ and $y_{i,l'}$. By the construction, this number is equal to the
number of blocks of $D_2$ containing the corresponding points $Q_l$ and $Q_{l'}$, namely $\overline{\lambda_2}$. The point $*$ is contained in exactly $r_1$ unions in the first coordinate. Since there are $n-\overline{\lambda_2'}$ such parallel classes, this case
gives
\begin{equation}
(n-\overline{\lambda_2'})\overline{\lambda_2}r_1
\end{equation}
dominoes.

Since one of the two cases above always occurs, we obtain
\begin{equation}
\lambda_{(1,2)}''
=
\overline{\lambda_2'}\,r_1r_2
+
(n-\overline{\lambda_2'})\,\overline{\lambda_2}\,r_1,
\end{equation}
which is the number of dominoes dominating the ordered pair $(\{*\},\{\#,+\})$. By the same argument, interchanging the roles of $D_1'$ and $D_2'$, we obtain
\begin{equation}
\lambda_{(2,1)}''
=
\overline{\lambda_1'}\,r_2r_1
+
(n-\overline{\lambda_1'})\,\overline{\lambda_1}\,r_2 .
\end{equation}

Let us show that 
\begin{equation}
\lambda_{(3,0)} ''=\lambda_1 ' \cdot r_1 \cdot b_2 
+3(\overline{\lambda_1 '}-\lambda_1 ' )\cdot \overline{\lambda_1}\cdot b_2
+(r_1 ' - \lambda_1 ' -3(\overline{\lambda_1 '}-\lambda_1 '))\cdot \lambda_1 \cdot b_2 .
\end{equation}
We count the number of dominoes dominating the ordered pair
$(\{*,\#,+\},\varnothing)$, where $*$, $\#$ and $+$ are fixed points of $D_1'$.

Since every parallel class of the resolvable design $D_1'$ partitions the point set, the three fixed points can occur within a parallel class in exactly one of the following three ways: all three points are contained in the same block, exactly two points are contained in one block and the third point is contained in another block, or all three points are contained in distinct blocks.

In the first case, the points $*$, $\#$ and $+$ are contained together in exactly $\lambda_1'$ blocks of $D_1'$. Let this common block be $x_{i,j}$. The number of dominoes dominating the pair $(\{*,\#,+\},\varnothing)$ is equal to the number of unions containing the block $x_{i,j}$ multiplied by $b_2$, since $\varnothing$ is a subset of every block in the second component. By the indexing, the block $x_{i,j}$ appears in the same number of unions as the number of blocks containing the point $P_j$ in $D_1$, which is $r_1$. Therefore, we obtain $b_2\cdot r_1$ dominoes for each such parallel class. Since there are $\lambda_1'$ such classes, in this case we get
\begin{equation}
\lambda_1'\cdot r_1\cdot b_2 .
\end{equation}

Furthermore, we consider the parallel classes of $D_1'$ in which exactly two of the points $*$, $\#$ and $+$ are contained in the same block, while the third point is contained in another block of the same class. Let us first count the number of such classes. The total number of blocks containing any two of the three points is $\overline{\lambda_1'}$. From this number, we subtract the number of blocks containing all three points, which is $\lambda_1'$, since this case has already been considered. Hence, the number of parallel classes corresponding to this case is
\begin{equation}
\overline{\lambda_1'}-\lambda_1'.
\end{equation}

Assume that points $*$ and $\#$ are contained in the same block $x_{i,j}$, while point $+$ is contained in another block $x_{i,j'}$. We count the dominoes containing the union of these two blocks. By the indexing, this number is equal to the number of blocks in $D_1$ containing both points $P_j$ and $P_{j'}$, which is $\overline{\lambda_1}$. This number is multiplied by $b_2$, since $\varnothing$ is a subset of every block in the second component.

Since the pair of points contained in the same block can be chosen in three ways, in this case we get
\begin{equation}
3(\overline{\lambda_1'}-\lambda_1')\cdot \overline{\lambda_1}\cdot b_2
\end{equation}
dominoes.

Finally, we consider the case when the three points are contained in three distinct blocks of the same parallel class. The number of such parallel classes is obtained by subtracting from the total number of occurrences of a point in $D_1'$, which is $r_1'$, the number of parallel classes in which at least two of the three points are contained in the same block.
The latter number is equal to
\begin{equation}
\lambda_1' + 3(\overline{\lambda_1'}-\lambda_1'),
\end{equation}
where $\lambda_1'$ corresponds to the case when all three points are contained in the same block, and $3(\overline{\lambda_1'}-\lambda_1')$ corresponds to the cases when exactly two points are contained in the same block.
Therefore, the number of parallel classes in this case is
\begin{equation}
r_1'-\lambda_1'-3(\overline{\lambda_1'}-\lambda_1').
\end{equation}

Let $* \in x_{i,j}$, $\# \in x_{i,j'}$, and $+ \in x_{i,j''}$. The number of dominoes obtained in this case is equal to the number of unions containing the blocks $x_{i,j}$, $x_{i,j'}$, and $x_{i,j''}$, multiplied by $b_2$, since $\varnothing$ is a subset of every block in the second component. By the indexing construction, this number of unions is equal to the number of blocks in $D_1$ containing the points $P_j$, $P_{j'}$, and $P_{j''}$, which is $\lambda_1$. Therefore, the contribution of this case is
\begin{equation}
(r_1'-\lambda_1'-3(\overline{\lambda_1'}-\lambda_1'))\cdot \lambda_1\cdot b_2
\end{equation}
dominoes.

Since exactly one of the above cases occurs, we finally obtain
\begin{equation}
\lambda_{(3,0)}''=
\lambda_1'\cdot r_1\cdot b_2
+3(\overline{\lambda_1'}-\lambda_1')\cdot \overline{\lambda_1}\cdot b_2
+(r_1'-\lambda_1'-3(\overline{\lambda_1'}-\lambda_1'))\cdot \lambda_1\cdot b_2 .
\end{equation}

By similar considerations, we obtain
\begin{equation}
\lambda_{(0,3)} ''=
\lambda_2' \cdot r_2 \cdot b_1
+3(\overline{\lambda_2'}-\lambda_2')\cdot \overline{\lambda_2}\cdot b_1
+(r_2'-\lambda_2'-3(\overline{\lambda_2'}-\lambda_2'))\cdot \lambda_2\cdot b_1 .
\end{equation}
\end{proof}

\begin{corollary}
A mixed $3$-design $D''$ constructed in Theorem \ref{tm-3} is $(r_1 r_2)$-resolvable.
\end{corollary}

\begin{proof}
The proof follows analogously to the proof of Corollary \ref{kor1} for mixed 2-designs.
\end{proof}

\begin{corollary}
If a mixed $3$-design $D$  from Theorem \ref{tm-3} is resolvable, then the mixed 3-design $D''$ constructed in Theorem \ref{tm-3} is also resolvable.
\end{corollary}

\begin{proof}
The proof follows analogously to the proof of Corollary \ref{kor2} for mixed 2-designs.
\end{proof}

\subsection{Construction of mixed $3$-designs from resolvable mixed $2$-designs}

In this subsection, we study the conditions under which the mixed design constructed in Theorem \ref{tm-2} is also a mixed $3$-design,  generalizing the corresponding result for classical designs obtained by Stinson, Swanson and van Trung in \cite{stinson}. In \cite[Lemma~2.3, Theorem~2.4]{stinson}, the authors showed that for a given resolvable $2$-design (they call it master design) and a $3$-design (named as the indexing design) in the Shrikhande-Raghavarao construction, the resulting design is a $3$-design if and only if the master design is itself a $3$-design, or the master design has block size $k=2$, or the indexing design has block size $k'=\frac{v}{2k}$. We apply this argument to mixed designs, where the
role of the master and indexing design is played by suitably constructed mixed $2$-design and mixed $3$-design.

We assume that the design $D$ used in this construction, obtained as in
Corollary \ref{ko-produkt-3} is a mixed $3$-design. Consequently, $k_1,k_2\geq 3$. Let $*$, $\#$, and $+$ be three distinct points of $D_1'$, and assume that these points are contained together in exactly $\alpha_1$ blocks of $D_1'$. Similarly to the argument used in the proof of Theorem \ref{tm-3}, there are  $3(\lambda_1 '-\alpha_1)$ parallel classes in which exactly two of these points occur in a common block, and $r_1'-\alpha_1-3(\lambda_1 '-\alpha_1)$ parallel classes in which $*$, $\#$, and $+$ occur in distinct blocks. For a set of three points $*$, $\#$, $+$ $\in D_1'$, let $\lambda_{ *, \#, +}^1$ denote the number of dominoes in the constructed mixed design $D''$ dominating the ordered pair $(\{*, \#, +\},\varnothing)$. Similarly, if $*$, $\#$, $+$ are three distinct points in $D_2 '$, let $\lambda_{ *, \#, +}^2$ denote the number of dominoes in the constructed mixed design $D''$ dominating pair $(\varnothing, \{*, \#, +\})$. 

We use the same notation as in Theorem \ref{tm-3}, throughout the following proofs.

\begin{lemma}\label{lema-lambda}
Let $D$ be a mixed $3$-$(v_1, k_1, v_2, k_2, \Lambda)$ design constructed in Corollary \ref{ko-produkt-3}, and let $D'$ be a resolvable mixed $2$-$(v_1', k_1', v_2', k_2', \Lambda')$ design constructed in Corollary \ref{ko-rjesivi-2}, and assume that $v_i'=k_i' \cdot v_i$, $i=1,2$. Let $D''$ be a mixed design constructed in Theorem \ref{tm-2}. Further, let three arbitrary points  $*$, $\#$, $+$ $\in D_i'$ occur in exactly $\alpha_i$ blocks of design $D_i'$, $i= 1, 2$. Then

\begin{equation}
\lambda^1_{*,\#,+}=\Big(\alpha_1 r_1+3(\lambda_1'-\alpha_1)\overline{\lambda_1}
+\big(r_1'-\alpha_1-3(\lambda_1'-\alpha_1)\big)\lambda_1\Big)b_2,
\end{equation}
\begin{equation}
\lambda^2_{*,\#,+}=b_1\Big(\alpha_2 r_2+3(\lambda_2'-\alpha_2)\overline{\lambda_2}
+\big(r_2'-\alpha_2-3(\lambda_2'-\alpha_2)\big)\lambda_2\Big).
\end{equation}
\end{lemma}

\begin{proof}
The result follows by considering the three possible distributions of the
three fixed points among the blocks of a parallel class, similarly as in the proof of Theorem \ref{tm-3}.
\end{proof}

\begin{tm}
Let $D$ be a mixed $3$-$(v_1, k_1, v_2, k_2, \Lambda)$ design constructed in Corollary \ref{ko-produkt-3}, and let $D'$ be a resolvable mixed
$2$-$(v_1', k_1', v_2', k_2', \Lambda')$ design constructed in Corollary \ref{ko-rjesivi-2}. Assume that $v_i'=k_i' \cdot v_i$, $i=1,2$, holds. A mixed design $D''$ constructed in Theorem \ref{tm-2} is a mixed $3$-design if and only if one of the following conditions holds:

\begin{enumerate}[label=(\roman*)]
\item $D_1'$ and $D_2'$ are $3$-designs,
\item $D_1'$ is a $3$-design, $k_2'=2$,
\item $k_1'=2$, $D_2'$ is a $3$-design,
\item $k_1'=k_2'=2$,
\item $D_1'$ is a $3$-design, $v_2=2k_2$,
\item $v_1=2k_1$, $D_2'$ is a $3$-design,
\item $k_1'=2$, $v_2=2k_2$,
\item $v_1=2k_1$, $k_2'=2$,
\item $v_1=2k_1$, $v_2=2k_2$.
\end{enumerate}
\end{tm}

\begin{proof}
In order for $D''$ to be a mixed $3$-design, we have to show that the
parameters $\lambda_{(3,0)}''$, $\lambda_{(0,3)}''$, $\lambda_{(1,2)}''$,
$\lambda_{(2,1)}''$ are constant, i.e. they do not depend on the choice of dominoes.

Firstly, the expressions for $\lambda_{(1,2)}''$ and $\lambda_{(2,1)}''$ obtained in the proof of Theorem \ref{tm-3} rely only on the fact that $D_1$, $D_2$, $D_1'$ and $D_2'$ are $2$-designs. Hence, it is sufficient to show that $\lambda^1_{*,\#,+}$ and $\lambda^2_{*,\#,+}$ do not depend on the choice of points $*$, $\#$ and $+$, i.e. that $\lambda_{(3,0)}''$ and $\lambda_{(0,3)}''$ are constant.

Since it holds that
\begin{equation}
\overline{\lambda_1}=\lambda_1 \cdot \frac{v_1-2}{k_1-2}, \quad
r_1=\lambda_1 \cdot \frac{(v_1-1)(v_1-2)}{(k_1-1)(k_1-2)},
\end{equation}

it follows, using Lemma \ref{lema-lambda}, that

\begin{align}
    \lambda^1_{*,\#,+}
    &=\Big(\alpha_1 r_1+3(\lambda_1'-\alpha_1)\overline{\lambda_1}
    +\big(r_1'-\alpha_1-3(\lambda_1'-\alpha_1)\big)\lambda_1\Big)b_2 \\ \nonumber
     &=\left( \alpha_1 \lambda_1 \cdot \frac{(v_1-1)(v_1-2)}{(k_1-1)(k_1-2)} +3(\lambda_1'-\alpha_1) \lambda_1 \cdot \frac{v_1-2}{k_1-2}+  (r_1'-\alpha_1-3(\lambda_1'-\alpha_1))\lambda_1 \right)b_2 \\ \nonumber 
     &=\left( \alpha_1 \lambda_1 \cdot \frac{(v_1-1)(v_1-2)}{(k_1-1)(k_1-2)}  + 3\lambda_1 ' \lambda_1 \frac{v_1-2}{k_1-2}-3 \alpha_1 \lambda_1 \frac{v_1-2}{k_1-2}+r_1 ' \lambda_1 -\alpha_1 \lambda_1 -3 \lambda_1 ' \lambda_1 +3 \alpha_1 \lambda_1  \right) b_2   \\ \nonumber 
       &= \lambda_1  \left( 3 \lambda_1 ' \frac{v_1-2}{k_1-2}+r_1 ' - 3 \lambda_1 ' \right) b_2+\alpha_1 \lambda_1 \left( \frac{(v_1-1)(v_1-2)}{(k_1-1)(k_1-2)}-3 \frac{v_1-2}{k_1-2}+2\right) b_2 \\ \nonumber  
    &= A_1+\alpha_1 B_1,  \nonumber
\end{align}

for constants $A_1$ and $B_1$. Similarly, we get

\begin{align}
    \lambda^2_{*,\#,+}=A_2+\alpha_2 B_2,
     \nonumber
\end{align}

for constants $A_2$ and $B_2$.

We know that $D''$ will be a mixed $3$-design if and only if one of the following holds:
\begin{enumerate}[label=(\roman*)]
    \item $\alpha_1$ and $\alpha_2$ are constant,
    \item $\alpha_1$ is constant and $B_2=0$,
    \item $B_1=0$ and $\alpha_2$ is constant,
    \item $B_1=B_2=0$.
\end{enumerate}

Firstly, if $\alpha_i>0$ is a constant, it follows that $D_i'$ is a $3$-design, for all $k_i'>2$. Secondly, if $\alpha_i=0$, it follows that
$k_i'=2$ ($D_i'$ is a degenerate $3$-design). Thirdly, let us consider under which conditions $B_i$ is equal to $0$. Since $k_1>2$,
\begin{align}
     & B_1=b_2 \lambda_1 \left( \frac{(v_1-1)(v_1-2)}{(k_1-1)(k_1-2)}-3\frac{v_1-2}{k_1-2}+2\right)=0  \nonumber \\
     & \Leftrightarrow \frac{(v_1-1)(v_1-2)}{(k_1-1)(k_1-2)}-3\frac{v_1-2}{k_1-2}+2=0   \nonumber\\
     & \Leftrightarrow (v_1-1)(v_1-2)-3(v_1-2)(k_1-1)+2(k_1-1)(k_1-2)=0  \nonumber \\
     & \Leftrightarrow v_1 ^2-3v_1k_1+2k_1 ^2=0  \nonumber \\
     & \Leftrightarrow (v_1-2k_1)(v_1-k_1)=0 \nonumber \\
     & \Leftrightarrow v_1=2k_1 \text{ or } v_1=k_1.
     \nonumber
\end{align}

Since $v_1'=k_1' v_1$, note that if $v_1=k_1$, then $D''$ will not be a
mixed $3$-design, since every block of $D_1'$ would then contain all
points. Similarly, we treat the condition $B_2=0$. So $B_i=0$ if and
only if $v_i=2k_i$, for $i=1,2$.

Combining the three cases considered above, we obtain the following:

\begin{enumerate}[label=(\roman*)]
    \item If both $\alpha_1>0$ and $\alpha_2>0$ are constant, then $D_1'$
    and $D_2'$ are $3$-designs (here $D''$ is a mixed $3$-design
    according to Theorem \ref{tm-3})
    \item If $\alpha_1>0$ is a constant and $\alpha_2=0$, then $D_1'$ is
    a $3$-design and $k_2'=2$
    \item Conversely, if $\alpha_2>0$ is a constant and $\alpha_1=0$,
    then $D_2'$ is a $3$-design and $k_1'=2$
    \item If $\alpha_1=\alpha_2=0$, then $k_1'=k_2'=2$
    \item If $\alpha_1>0$ is a constant and $B_2=0$, then $D_1'$ is a
    $3$-design and $v_2=2k_2$
    \item Conversely, if $\alpha_2>0$ is a constant and $B_1=0$, then
    $D_2'$ is a $3$-design and $v_1=2k_1$
    \item If $\alpha_1=0$ and $B_2=0$, then $k_1'=2$ and $v_2=2k_2$
    \item Conversely, if $\alpha_2=0$ and $B_1=0$, then $k_2'=2$ and
    $v_1=2k_1$
    \item Finally, if $B_1=B_2=0$, then $v_1=2k_1$ and $v_2=2k_2$.
\end{enumerate}
\end{proof}

\section{Conclusion} \label{conclusion}

In this paper, we generalize the Shrikhande-Raghavarao construction of $2$-designs to the mixed block designs introduced by Martin (\cite{martin-mixed}). We obtain a general construction of mixed $2$-designs from a mixed $2$-design, and a mixed $2$-design built from two resolvable designs, and we show that the resulting designs are resolvable. We further extend this construction to mixed $3$-designs, and characterize exactly when a mixed $3$-design arises from the mixed $2$-design construction, generalizing the analogous result of Stinson, Swanson and van Trung (\cite{stinson}) for 2-designs.

\section{Statements and Declarations}

\subsection{Declaration of competing interests}

The authors declare no conflict of interest.

\section*{Acknowledgement}
This work was supported by the Croatian Science Foundation under the project number HRZZ-IP-2022-10-4571 and by European Union-NextGenerationEU, project number uniri-iz-25-46-KonGeoGraGru.

\end{document}